\documentclass{amsart}
\usepackage{amsthm,amstext,amsmath,amscd,amssymb,latexsym}
\usepackage{color}
\usepackage[matrix,arrow]{xy}
\usepackage{amsfonts,enumerate,array}
\usepackage[colorlinks=true]{hyperref}
\usepackage{todonotes}
	\usepackage{verbatim}
\usepackage[toc,page]{appendix}
\usepackage{tikz}
\usetikzlibrary{decorations.pathreplacing}

\newcommand{\PP}{\mathbb{P}}

\newcommand{\ZZ}{{\mathbb Z}}

\DeclareMathOperator{\Bl}{Bl}

\DeclareMathOperator{\Pic}{Pic}
\DeclareMathOperator{\Cr}{Cr}
\DeclareMathOperator{\Eff}{Eff}

\DeclareMathOperator{\Mov}{Mov}

\DeclareMathOperator{\adeg}{adeg}
\DeclareMathOperator{\mdeg}{multideg}

\newcommand{\paper}{: \begin{it}}
\newcommand{\jour }{, \end{it}}

\newtheorem{theorem}{Theorem}[section]
\newtheorem*{theorem*}{Theorem}
\newtheorem{lemma}[theorem]{Lemma}
\newtheorem{proposition}[theorem]{Proposition}
\newtheorem{corollary}[theorem]{Corollary}

\newtheorem{question}[theorem]{Question}
\theoremstyle{definition}
\newtheorem{definition}[theorem]{Definition}

\newtheorem{remark}[theorem]{Remark}

\theoremstyle{remark}

\numberwithin{equation}{section}

\title{On Weyl divisors on blow-ups of Products of projective spaces
}

\author{Olivia Dumitrescu}
\address{
Olivia Dumitrescu:
University of North Carolina at Chapel Hill\\
340 Phillips Hall,\\
CB 3250, Chapel Hill,\\
 NC 27599-3250}

\address{and Simion Stoilow Institute of Mathematics\\
Romanian Academy\\
21 Calea Grivitei Street\\
010702 Bucharest, Romania}
\email{dolivia@unc.edu}

\author{Yuqian Zhang}
\address{Yuqian Zhang: University of North Carolina at Chapel Hill, Chapel Hill,\\
 NC 27599-3250}
\email{yuqianz@unc.edu}



\begin{document}
\begin{abstract} 
In this paper we study divisors on blow-ups of homogeneous products of projective spaces in general points. We 
introduce \emph{$(i)$ Weyl divisors} and \emph{divisorial $(i)$ classes}  for $i\in \{-1,0,1\}$  using the theory of Dolgachev and Mukai of root systems and intersection pairing of divisors on such spaces. We generalize Noether's inequality, and following Nagata's original approach, we prove that the two concepts we introduce are equivalent for $i\in\{-1,0\}$. Moreover, we prove that the irreducibility condition from the definition of divisorial $(-1)$ classes can be replaced by the numerical condition of having non-negative intersection with all divisorial $(-1)$ classes of smaller degree via the Dolgachev-Mukai pairing.
\end{abstract}

\maketitle
{ \hypersetup{linkcolor=black} \tableofcontents}
\setcounter{section}{0}

\section{Introduction}

In 1900, Hilbert posed 23 problems at the International Congress of Mathematics in Paris. Hilbert's fourteenth problem encountered several modifications; among them, one was due to Zariski, 1953 \cite{zariski}. In 1958, Nagata gave a counterexample to Hilbert's 14th problem \cite{nagatab, nagata, nagata1, nagataL} proving that the Cox ring of the blow-ups of the projective plane at $16$ general points is not finitely generated. In his counterexample, Nagata proves that for such spaces there exists a bijective correspondence 
between $(-1)$ curves, or irreducible exceptional curves of the first type, and the orbit of the Weyl group under the class of an exceptional divisor, called pre-exceptional type of first kind. 

In \cite{dp}, Dumitrescu-Priddis present a generalization of the correspondence used by Nagata for the blow-ups of projective space at $s$ general points, $\Bl_s\mathbb{P}^{a-1}$.   For  $i=-1$, some of their results were previously proved by Laface-Ugaglia \cite{LUst} for $\Bl_s\mathbb{P}^{a-1}$, by other methods. The results of \cite{dp} were used by Stenger and Xie in \cite{sx} to investigate the birational geometry of the movable cone and the effective divisorial cone of $\Bl_8\mathbb{P}^3$. The work of \cite{dp} is also used in order to determine accumulation points of Weyl divisors in $\Bl_s\mathbb{P}^{a-1}$ \cite{bdps2}, \cite{bdps3}.

Throughout this paper, we use $X_s^{a,p}:=\Bl_{s}(\PP^{a-1})^{p-1}$ to denote the blow-ups of a homogeneous product of projective spaces in a collection of $s$ general points $p_1,\dots,p_s$. Although the birational geometry of the spaces $\Bl_s\mathbb{P}^{a-1}$  was investigated in many articles, little is known about the geometry of $X^{a,p}_s$. The theory of Weyl groups, root systems, and Cremona transformations in $X^{a,p}_s$ was studied by Dolgachev \cite{Dolgachev, Dolgachev book, Dolgachev product}  and Mukai \cite{Mukai, Mu, Mu05}. It was proven that $X^{a,p}_s$ is a Mori dream space if and only if $\frac{1}{a}+\frac{1}{p}+\frac{1}{s-a}>1$ in \cite{Mu} and \cite{CT}. For Mori dream spaces, the extremal rays of the effective cone of $X^{a,p}_s$ are the $(-1)$ Weyl divisors, Theorem 2.7 of \cite{CT} (see also \cite{DM4}). A new point of view regarding the birational geometry of spaces $X^{a,p}_s$ will be exposed by Dumitrescu and Miranda in \cite{DM4}. The authors of \cite{DM4}  also use some of the results exposed here to study accumulation points of $(-1)$ Weyl divisors in $X^{a,p}_s$. 

A natural question is to  determine the birational geometry of the movable cone  $\Mov(X^{a,p}_s)$ and the effective divisorial cone $\Eff(X^{a,p}_s)$ for $X^{a,p}_s=\Bl_s(\mathbb{P}^{a-1})^{p-1}$ a Mori dream space.

 \subsection{Further directions} Let $X$ be a Mori dream space  $X$  of dimension $n$,  a 
$\mathbb{Q}$-factorial
 projective variety with finitely generated Cox ring.  There exists a finite collection of small $\mathbb{Q}$-factorial modifications $f_i :X\dashrightarrow X_i$, \cite{HuKeel}  so that 
 the movable cone of $X$  admits a finite rational polyhedral decomposition into the nef chambers
\begin{equation}\label{Mov cone}
	\Mov(X)=\bigcup f_i^*(Nef(X_i)).
\end{equation}

For any integer $0 \le k \le \dim X-1$,  consider $\mathcal{D}_k$  the closure in the N\'eron-Severi space $N^1(X)_\mathbb{R}$ of the cone of numerical classes of divisors on $X$ whose stable base locus has codimension larger than $k$, and denote its dual by $\mathcal{D}_k^{\vee}$. Further define $\mathcal{C}_k$ to be the closure of the cone in $N_1(X)_\mathbb{R}$ 
generated by classes of $k$-\emph{moving} curves, i.e., classes of irreducible curves moving in a family that sweeps out an $(n-k)$-dimensional subvariety of $X$ as defined \cite{bdps1}. Remark 4.1 \cite{bdps1} implies that $\mathcal{C}_k\subset \mathcal{D}_k^{\vee}.$ For a Mori dream space $X$ with $h^1(\mathcal{O}_X) = 0$, its effective cone
$\Eff(X)$ admits a wall-and-chamber decomposition called {\it the stable base locus decomposition} that is a refinement of the Mori chamber decomposition, see
e.g. \cite{Hui17} Section 4.1.3, and \cite{ bdps2} Section 2.4.
In this paper we ask  Question \ref{chamber decomposition} and Question \ref{question 2} that can extend beyond the MDS hypothesis.

\begin{question}\label{chamber decomposition}
	Let $X^{a,p}_s=\Bl_s(\mathbb{P}^{a-1})^{p-1}$ be a Mori dream space.
\begin{enumerate}
 \item Does the stable base locus chamber decomposition of the effective divisorial cone of $X^{a,p}_s$ coincide with its Mori chamber decomposition?

 \item Does the strong duality $\mathcal{C}_k = \mathcal D_k^\vee$ hold for $0 \le k \le n-1$?
    
 \item Are the walls of the chamber decomposition of the movable cone $\Mov(X^{a,p}_s)$  into the nef cones of its $\mathbb{Q}$-factorial modifications of Eq. \ref{Mov cone}, given by hyperplane arrangements induced by Weyl group orbits on curve classes?
 \end{enumerate}
\end{question}

 Question \ref{chamber decomposition} parts (1), (2) and (3) above hold for $p=2$. For $p=2$ the birational geometry of the Mori dream space $\Bl_{n+3}\mathbb{P}^{n}$ was first studied by Mukai and
Bauer due to its connection to the moduli space of rank 2 parabolic vector bundles
over $\mathbb{P}^{1}$. Moreover, part (2) of  Question \ref{chamber decomposition}  is proved in Theorem 1.2 of \cite{bdps1}, while part (1) and part (3) are proved in \cite{bdps1}, \cite{ bdps2} for  $\Bl_s\mathbb{P}^{a-1}$ a Mori dream space. 
 
 A first step towards understanding Question \ref{chamber decomposition} is to investigate the theory of  Weyl group actions on divisors on $X_s^{a,p}$. More precisely, in this paper we  use the work of Dolgachev and Mukai on root systems and intersection pairing on divisors on  $X_s^{a,p}$, and
 we generalize the correspondence used by Nagata and results of \cite{dp} to arbitrary $p$ and $a$.

This paper is organized as follows. Section \ref{chapter 2} goes over the basic definitions, notations, and previous results
such as Root Systems, Section \ref{ss:weylgroup} and Dolgachev-Mukai pairings for $X_s^{a,p}:=\Bl_{s}(\PP^{a-1})^{p-1}$, Section \ref{s:pairing}. In particular, we recall the Cremona transformation definition, Section \ref{cremona} and the Weyl group, and we introduce the canonical divisor for $X^{a,p}_s$, Equation \eqref{eq:canonical}. In Section \ref{chapter 2}  we prove that the Weyl group preserves the Dolgachev-Mukai pairing of $X^{a,p}_s$, Theorem \ref{thm:cc}.

In Chapter \ref{chapter 3}, we define $(i)$ Weyl divisors and divisorial $(i)$ classes,  Definition \eqref{def:product-divisorial-class} for $i\in\{-1,0,1\}$. We further prove that a divisorial $(i)$ class is preserved under the Weyl group action. Corollary \ref{weyl group}  proves that the Weyl group preserves the Dolgachev-Mukai pairing.

In Section \ref{Noether} the main result we prove is Theorem \ref{thm:product-noether}, which is reformulated below.

\begin{theorem}[Theorem \ref{thm:product-noether} Generalized Max Noether inequality]
 Let \(d_i\ge0\) and $d=\sum_{i=1}^{p-1} d_i$ with \(d\ge m_j\ge0\) for all $i,j\ge0$ satisfying

\begin{equation}
\left\{
\begin{aligned}
(a-1)d^2
-
\sum_{i=1}^{p-1}d_i^2
-
\sum_{j=1}^s m_j^2
&=
c+e,\\
ad-\sum_{j=1}^s m_j
&=
c+2.
\end{aligned}
\right.
\end{equation}

where \(c\) and \(e\) are two integers satisfying
$-2\le c\le0,$ and $-2\le e\le1.$ \\
If $d=1$ further assume that $c+e<0$. Let
\(d_k=\max\{d_1,\ldots,d_{p-1}\}.\) Assume that the multiplicities \(m_j\)'s are arranged in decreasing order. Then
$$
m_1+\ldots+m_a>(a-1)d-d_k.
$$
Here we use the convention that $m_i=0$ for $i>s$ when $s<a$.

\end{theorem}

As a corollary, we obtain that if \(D\) is a divisor of the form in Eq. \eqref{eq:product-divisor} satisfying the hypothesis of Theorem \ref{thm:product-noether}, then the divisor $D$ can be Cremona reduced to a divisor of a smaller multidegree  $d$.

 In Section \ref{Nagata} we prove a Base Locus Lemma for $(-1)$ Weyl divisors, Lemma \ref{lem:base locus lemma}. In particular, the results in this section imply that irreducible effective divisors of prescribed self intersection and anticanonical degree do not exist, Theorem \ref{thm:dol} and Corollary \ref{coro}.
 The main result of Section \ref{Nagata} is a generalization of Nagata's correspondence for planar $(-1)$ curves, Theorem \ref{thm:weyl3}, reformulated below. Theorem \ref{thm:weyl3} implies that $D$ is a divisorial $(-1)$ class if and only if it is in the orbit of an exceptional divisor.

\begin{theorem}[Theorem \ref{thm:weyl3}] Let  $D$ be a divisor in $\Pic X_s^{a,p}$. Then $D$ is a divisorial $(i)$ class if and only if it is an $(i)$ Weyl divisor for $i\in\{-1,0\}$.

\end{theorem}

 For $p=2$ we recall that Dumitrescu-Miranda introduced $(i)$ Weyl lines and numerical $(i)$ classes in $\Bl_s\mathbb{P}^{a-1}
 $  for $i\in \{-1,0,1\}$  \cite{dm1, dm2, dm3}. In  \cite{dm2, dm3}, the authors prove that the two concepts of curve classes identify for Mori dream spaces, Theorem 1.3 \cite{dm2}. Moreover, using similar arguments as in M. Noether's inequality, they prove that there exists a bijective correspondence between the concepts of $(i)$ Weyl lines and numerical $(i)$ classes for $\Bl_s\mathbb{P}^{3}$  and $i\in \{-1,0,1\}$ in Theorem 6.6 of \cite{dm3}. Using Coxeter theory, the work of \cite{dm2, dm3} proves that there exists a sequence of degree increasing Cremona transformations to realize the $(i)$ Weyl curves, Statement B, page 3 \cite{dm3}. This property has not been established for the Weyl group orbit on a general curve class; nevertheless, it is known to have important consequences such as the identification of the walls of the chamber decomposition of the movable divisorial cone \cite{bdps2}.
 
 Theorem \ref{theor} provides an analogous statement for $(i)$ Weyl divisors in  $X_s^{a,p}$ for $i\in \{-1,0\}$.
 
\begin{theorem}\label{theor} Let $W$ a $(-1)$ Weyl divisor on $\Pic X_s^{a,p}$. Then there exist  some $j\in\{1,\cdots,s\}$ and some
elements of the Weyl group $w_1,\dots, w_q\in W^{a,p}_s$, with a strictly increasing multidegree $$W=(w_q\circ w_{q-1} \circ \ldots \circ w_1)(E_j)$$ i.e. $\mdeg (w_k\circ\ldots \circ w_1(E_j))<\mdeg (w_{k+1}\circ\ldots \circ w_1(E_j))$ for any $1\leq k\leq q-1$.
\end{theorem}

Indeed, a $(-1)$ Weyl divisor is a $(-1)$ divisorial class so it satisfies Theorem \ref{thm:product-noether} and Theorem \ref{thm:weyl3}.

Irreducibility of a divisor can be a challenging property to check in algebraic geometry. In Section \ref{s:irreduc} the most important result that we prove is an irreducibility criterion for divisorial $(i)$ classes, Theorem \ref{thm:do2}, stating that the irreducibility of $(i)$ classes can be verified by a numerical criterion.

\begin{theorem}[Theorem \ref{thm:do2}] Let $i\in \{-1,0\}$. The divisor $D$ is a divisorial $(i)$ class on $X_s^{a,p}$ if and only if $D$ is effective satisfying numerical conditions \eqref{eq:product-divisorial-numerical} and for all multidegrees $0<d'<d$ and all divisorial $(-1)$ classes $D'$ of multidegree $d'$ we have $\langle D, D' \rangle\geq 0$.
\end{theorem}

\subsection*{Acknowledgements} 
This work has been produced in the Spring of 2026 without the use of Artificial Intelligence. The current and past work of the authors did not involve any software packages neither the AI help.

 The authors would also like to thank the Max Planck Institute for Mathematics, Leipzig, the Institute of Mathematics of the Romanian Academy IMAR, Bucharest,  RIMS Kyoto,  IHES Bures-sur-Yvette, and the Max Planck Institute for Mathematics Bonn  for their hospitality during the long visits in 2026, 2025, 2024, and 2023. The first author would like to thank  Isabel Stenger and Zhixin Xie for their invitation to visit the University of Hannover. We also thank Inder Kaur for the conversations at the University of North Carolina at Chapel Hill and ICERM Brown University.
 
 The authors are supported by the NSF FRG grant  DMS 2152130.

\section{Root systems}\label{chapter 2}
  Respecting the convention, we will be working with the homogeneous product of projective spaces blown up in $s$ general points, $X_s^{a,p}:=\Bl_{s}(\PP^{a-1})^{p-1}$.
In this section, we define the Cremona transformations on $X_s^{a,p}$, Subsection \ref{cremona}. Following Dolgachev,  we further define the Root systems and Weyl groups on $X_s^{a,p}$, Section \ref{ss:weylgroup}. In Section \ref{s:pairing} we provide the Dolgachev-Mukai pairing, and Theorem \ref{thm:cc} proves that the intersection pairing \eqref{eq:pair} is preserved under Cremona transformation.

 The Picard group is generated by $\Pic X_s^{a,p}=\langle H_1,\dots,H_{p-1},E_1,\dots,E_s \rangle$, where $H_i$ is a general hyperplane in each $\PP^{a-1}$ and $E_i$ is the exceptional divisor corresponding to the point $p_i$. A general divisor $D\in \Pic X_s^{a,p}$ can be written in terms of degrees $d_i$ and multiplicities $m_i$:
\begin{equation}\label{eq:product-divisor}
D=\sum_{i=1}^{p-1}d_iH_i
-\sum_{j=1}^s m_jE_j,
\end{equation}
where \(d_i,m_j\in\mathbb Z\). We set
\(d:=\sum_{i=1}^{p-1}d_i\) to be the multidegree, and let $k$ be the index such that
\(d_k =\max\{d_1,\ldots,d_{p-1}\}\).

\subsection{Cremona transformation}\label{cremona}

This section relies on the work of Mukai and Dolgachev. The standard Cremona transformation based at the $a$ coordinate points of $(\PP^{a-1})^{p-1}$ is defined to be the birational map
\begin{align*}
&\left([x_1^1:\ldots:x_a^1],[x_1^2:\ldots:x_a^2],\ldots,[x_1^{p-1}:\ldots:x_{a}^{p-1}]\right)\\
&\qquad\rightarrow 
\left(\left[\frac{1}{x_1^1}:\ldots: \frac{1}{x_{a}^1}\right],
\left[\frac{x_1^{2}}{x_1^{1}}: \ldots: \frac{x_a^{2}}{x_{a}^{1}}\right], 
\ldots,
\left[\frac{x_1^{p-1}}{x_1^{1}}: \ldots: \frac{x_a^{p-1}}{x_{a}^{1}}\right]\right).
\end{align*}
The first $a$ points are chosen to be the coordinate points of each copy of $\PP^{a-1}$ by projective transformation in each copy. 

By blowing up, it lifts to a strong birational map on $X_s^{a,p}\dashrightarrow X_s^{a,p}$, which is an isomorphism in codimension 1. Moreover, it induces an automorphism of the Picard group of $X_s^{a,p}$
for $s\geq a$ points and by abuse of notation we will denote $\Cr: \Pic X_s^{a,p}\stackrel{}{\rightarrow} \Pic X_s^{a,p}$
via the rule 
\begin{equation}\label{eq:crem}
\Cr D
:=
(d_1-k)H_1+\sum_{i=2}^{p-1}d_iH_i
-\sum_{j=1}^{a}(m_j-k)E_j-\sum_{j=a+1}^s m_jE_j
\end{equation}
where 
\[
k:=m_1+\ldots+m_a-\big((a-1)d-d_1\big).
\] 
and $d$ stands for the multidegree in equation \eqref{eq:product-divisor}.

Denote the anticanonical divisor on $X_s^{a,p}$ by
\begin{equation}\label{eq:canonical}
-K_{X_s^{a,p}} := a\sum_{i=1}^{p-1}H_i - \left((a-1)(p-1)-1\right)\sum_{j=1}^sE_j.
\end{equation}
and the anticanonical degree of divisor D is defined to be
\begin{equation}
    \adeg(D) := \frac{1}{dim X_s^{a,p}-1}\langle D, -K_{X_s^{a,p}} \rangle
\end{equation}
where $\langle,\rangle$ is the Dolgachev-Mukai pairing defined below \ref{s:pairing}.

Note that this map is defined by the first copy of $\PP^{a-1}$, by $H_1$, respectively. Defining this map by an arbitrary copy is equivalent, as they are conjugate under the Weyl group action.

\begin{remark}\label{rem:cr} The standard Cremona transformation of $X_s^{a,p}$ (1) is an involution of $X_s^{a,p}$, that (2) fixes canonical divisor of $X_s^{a,p}.$

\begin{enumerate}
\item\label{item:CrInvolution} $\Cr \Cr D = D$
\item\label{item:CrCanon} $\Cr K_{X_s^{a,p}}=K_{X_s^{a,p}}$.
\item\label{item:CrEffective} If $D$ is an effective divisor on $X_s^{a,p}$ if and only if $\Cr D$ is effective on $X_s^{a,p}$.

\end{enumerate}
\end{remark}

We can generalize the map $\Cr$ to include any subset $I\subset \{1,2,\dots , s\}$ of size $a$ by precomposing $\Cr$ with a projective transformation, taking the points indexed by $I$ to the $a$ coordinate points of $(\PP^{a-1})^{p-1}$. This transformation is also called a \emph{standard Cremona transformation}, and we denote it by $\Cr_I$. In other words, a standard Cremona transformation is a transformation projectively equivalent to $\Cr$. Obviously, the properties of Remark~\ref{rem:cr} also hold for $\Cr_I$. Similarly, we can consider these maps defined by any copy of $\PP^{a-1},$ which will be denoted by $\Cr_I^{H_j}$

\subsection{Root systems and Weyl groups.}\label{ss:weylgroup}
For $s\geq a$ let $L$ be a lattice of rank $s+p-1$ with orthogonal basis $H_1, \ldots, H_{p-1}, E_1, \ldots, E_s$. The orthogonal complement of the canonical divisor $K_{X_s^{a,p}}$ (see Equation~\eqref{eq:canonical}) has basis $\mathcal{B}$ given by
\begin{align*}
\alpha_1:=E_1-E_2, \quad \alpha_2:=E_2-E_3, \quad&\ldots\quad \alpha_{s-1}:=E_{s-1}-E_{s}, \\ 
\alpha_{s}:=H_1-\sum_{i=1}^{a}E_i,\quad
\alpha_{s+1}:=H_1-H_2,  
\quad&\ldots\quad \alpha_{s+p-2}:=H_{p-2}-H_{p-1},
\end{align*}
that becomes a root system for the vector space $V=\Pic(X_s^{a,p})\otimes_{\mathbb{Z}} \mathbb{R}$. The dual base is $\mathcal{B}^{\vee}=\{\alpha_1^{\vee}, \ldots, \alpha_{s+p-2}^{\vee}\}$ in $N_1(X_s^{a,p})$,  where 
$\alpha_i^{\vee}=f_i-f_{i+1}$ for $i\leq s-1,$ $\alpha_j^{\vee}=-l_j+l_{j+1}$ for $s+1\le j \le s+p-2,$ and
\[\alpha_s^{\vee}=(a-2)l_1+(a-1)\displaystyle\sum_{j=1}^{p-1}l_j-\displaystyle\sum_{i=1}^{a}f_i.\] 
Here, $f_i$ denotes the class of a line in the exceptional divisor $E_i$ and $l_i$ a general line class on a copy of projective space $\PP^{a-1}$ in the product, so $f_i\cdot E_i=-1$ and $l_i\cdot H_i=1$.
Let $T_i:V\stackrel{}{\rightarrow}V$ be the simple reflections for $1\leq i\leq s+p-2$ defined by
\[
T_i(x):=x+\alpha_i^{\vee}(x)\cdot \alpha_i.
\]

For any $i<s$, we see that $T_i(E_{i})=E_{i+1}$ and $T_i(E_{i+1})=E_{i}$ and $T_i$ leaves the other bases elements of $\Pic(X_s^{a,p})$
fixed. Similarly, for any $s+1\le j \le s+p-2,$ $T_j(H_{j})=H_{j+1}$ and $T_j(H_{j+1})=H_{j}$ and leaves others fixed,
while

\begin{equation}\label{eq:weylgenerators}
\begin{alignedat}{2}
T_s(H_1)&=(a-1)H_1-(a-2)\sum_{i=1}^{a} E_i\\ 
T_s(H_j)&=H_j+(a-1)(H_1-\sum_{i=1}^{a} E_i)\\ 
T_s(E_i)&=H_1-\sum_{k\neq i, k=1}^{a} E_{k}  &&\text{for } i\leq a\\
T_s(E_i)&=E_i &&\text{for } i>a
\end{alignedat}
\end{equation}

From this description, we can recognize $T_s$ as the automorphism induced by $\Cr^{H_1}_I$, $I=\{1,\ldots,a\}$, on $\Pic (X_s^{a,p})$ as described in \eqref{eq:crem}.
The Dynkin diagram of the group generated by the $T_i$ for $1\leq i\leq s+p-2$ is often described as $T_{a, s-a, p}$, which denotes a T-shaped graph with three legs of length, including the connecting point, $p$, $a$ and $s-a$, resp.

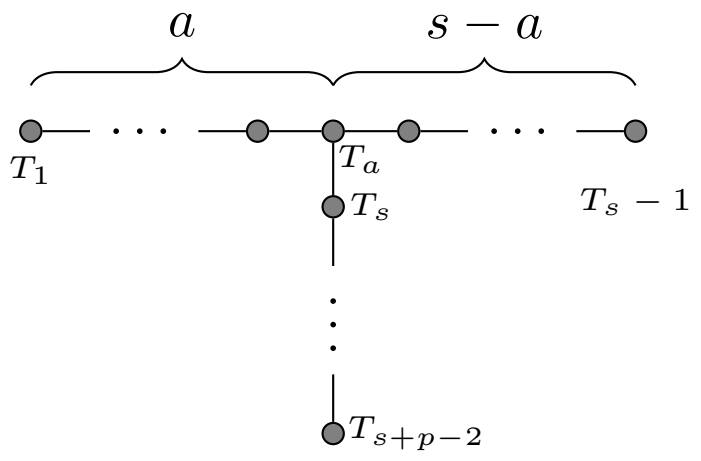
\begin{figure}[h]%{
	\centering
	\begin{tikzpicture}[xscale=.5,yscale=.5] 

\begin{scope}[every node/.style={circle, draw, fill=black!50, inner sep=0pt, minimum width=4pt}]
	\node[label= {[font=\tiny] below:$T_1$}] (n1) at (-4,0) {};
	\node (na-1) at (-1,0) {};
	\node[label= {[font=\tiny]south east:$T_a$}] (na) at (0,0) {};
	\node[label= {[font=\tiny]right:$T_{s}$}] (ns) at (0,-1) {};
    \node[label= {[font=\tiny]right:$T_{s+p-2}$}] (ns+p-2) at (0,-4) {};
	\node (na+1) at (1,0) {};
	\node[label= {[font=\tiny] below:$T_s-1$}] (ns-1) at (4,0) {};

\end{scope}

	\node (nd2) at (2.5,0) {$\dots$};
    \node (nd1) at (-2.5,0) {$\dots$};
    \node (nd3) at (0,-2.5) {\rotatebox{90}{$\dots$}};
	
	\foreach \from/\to in {n1/nd1,nd1/na-1,na-1/na,
    na/ns,ns/nd3,nd3/ns+p-2,
    na/na+1,na+1/nd2,nd2/ns-1}
	\draw (\from) -- (\to);

	\draw [decorate,decoration={brace,amplitude=5pt,raise=2ex}]
	(-4,0) -- (0,0) node[midway,yshift=2em]{$a$};
	\draw [decorate,decoration={brace,amplitude=5pt,raise=2ex}]
	(0,0) -- (4,0) node[midway,yshift=2em]{$s-a$};

	\end{tikzpicture}
	\caption{Dynkin diagram for $T_{a,s-a,p}$}
%}
\end{figure}

\begin{definition}
The \emph{Weyl group} $W_s^{a,p}$  is defined to be the group generated by all simple reflections $T_i$ on $X_s^{a,p}$ where $1\leq i\leq s+p-2$.
\end{definition}

\begin{remark}\label{rem:composition}
Any element of the Weyl group $w\in W_s^{a,p}$ is a composition of standard Cremona transformations based at arbitrary subsets of $a$ points of $\{p_1,\ldots, p_s\}$ and choice of hyperplane classes. In other words, there exist index subsets $I_1,\ldots, I_t$, where $I_j\subset \{p_1,\ldots, p_s\}$ and $|I_j|=a$, together with a sequence of hyperplane classes $H_{i_1},\ldots,H_{i_t}$, so that
\begin{equation}\label{weyl group element}
w=\Cr_{I_1}^{H_{i_1}}\circ \Cr_{I_2}^{H_{i_2}} \circ \ldots \circ \Cr_{I_t}^{H_{i_t}}.
\end{equation}

Obviously the inverse of $w$ in the Weyl group $W_s^{a,p}$ is
\[
w^{-1}=\Cr_{I_t}^{H_{i_t}}\circ \Cr_{I_{t-1}}^{H_{i_{}t-1}} \circ \ldots \circ \Cr_{I_1}^{H_{i_1}}.
\]
\end{remark}

\begin{corollary}\label{cor:cre}
Properties~\eqref{item:CrCanon} and \eqref{item:CrEffective} 
of Remark~\ref{rem:cr} hold for any Weyl group element $w\in W_s^{a,p}$.
\end{corollary}

The group of \textit{birational automorphisms} of a projective space $\mathbb{P}^n$ is called  Cremona group (see e.g. \cite{Dolgachev}).

\subsection{The Dolgachev-Mukai pairing.}\label{s:pairing}

We introduce a pairing on Picard group $\Pic(X_s^{a,p})$ following \cite{Mu} (recall the description of $\Pic X_s^{a,p}$ in \eqref{eq:product-divisor}):
\[
\langle , \rangle: \Pic X_s^{a,p}\times \Pic X_s^{a,p}\to \ZZ.
\]
The pairing has a simple description:
\begin{equation}\label{eq:pair}
\begin{split}
\langle H_i, H_j\rangle &= a-1 -\delta_{i,j},\\
\langle H_j, E_i\rangle &= 0,\\
\langle E_i, E_j\rangle &= -\delta_{i,j}.
\end{split}
\end{equation}

For $n=2$, the Dolgachev-Mukai pairing $\langle C, F \rangle=C \cdot F$ coincides with the intersection product of two general divisors (curves) $C$ and $D$ on $X$.

\begin{theorem}\label{thm:cc}
The Cremona transformation on $X_s^{a,p}$ preserves the Dolgachev-Mukai pairing and the anticanonical degree of divisors, for $s\geq a$.
\end{theorem}

\begin{proof}

Let
\[
D:=\sum_{i=1}^{p-1}d_iH_i-\sum_{j=1}^s r_jE_j
\qquad\text{and}\qquad
F:=\sum_{i=1}^{p-1}f_iH_i-\sum_{j=1}^s r_jE_j
\]
be divisors on \(X_s^{a,p}\), with \(m_j,r_j\geq 0\). Set
\[
d:=\sum_{i=1}^{p-1}d_i
\qquad\text{and}\qquad
f:=\sum_{i=1}^{p-1}f_i.
\]
We select a set $I\subset \{p_1, \ldots, p_s\}$ of the blown up point of size $a$, $|I|=a$ and a choice of hyperplane classes $H_r$. Then we denote $\Cr:=\Cr_I^{H_r}$. From the description of the product Cremona action, we see
\begin{align*}
\Cr D
&:=
(d_r-k_D)H_r+\sum_{i\neq r}d_iH_i
-\sum_{j\in I}(m_j-k_D)E_j-\sum_{j\not \in I} m_jE_j,\\
\Cr F
&:=
(f_r-k_F)H_r+\sum_{i\neq r}f_iH_i
-\sum_{j\in I}(r_j-k_F)E_j-\sum_{j\not \in I} r_jE_j,
\end{align*}
where $k_D:=\sum_{i\in I} m_i
-\big((a-1)d-d_r\big)$ and $k_F:=\sum_{j\in I} r_j
-\big((a-1)f-f_r\big).$

Then
\begin{align*}
\langle \Cr D,\Cr F\rangle
&=
(a-1)(d-k_D)(f-k_F)
-(d_r-k_D)(f_r-k_F)
-\sum_{i\neq r}d_if_i\\
&\qquad
-\sum_{j\in I}(m_j-k_D)(r_j-k_F)
-\sum_{j \not \in I} m_jr_j\\
&=
((a-1)df
-\sum_{i\neq r}d_if_i
-\sum_{j\not \in I} m_jr_j)
+k_D(\sum_{j\in I}r_j-(a-1)f-f_r)\\
&\qquad
+k_F(\sum_{j\in I}m_j-(a-1)d-d_r)
-2k_Dk_F
\\
&=
\langle D,F\rangle
+k_Dk_F
+k_Fk_D
-2k_Dk_F\\
&=
\langle D,F\rangle.
\end{align*}

It remains to check that the anticanonical degree is preserved. Recall that, by property~\eqref{item:CrCanon} of Remark~\ref{rem:cr}, the anticanonical divisor $-K_{X_s^{a,p}}$ is invariant under the Weyl group action on  $X_s^{a,p}$
\[
\Cr(-K_{X_s^{a,p}})=-K_{X_s^{a,p}}.
\]
Therefore
\begin{align*}
\adeg(D)
&=
\frac{1}{(a-1)(p-1)-1}
\langle D,  -K_{X_s^{a,p}}\rangle\\
&=
\frac{1}{(a-1)(p-1)-1}
\langle\Cr D, \Cr -K_{X_s^{a,p}}\rangle\\
&=
\frac{1}{(a-1)(p-1)-1}
\langle\Cr D,  -K_{X_s^{a,p}}\rangle\\
&=
\adeg(\Cr D).
\end{align*}
\end{proof}

\begin{corollary}\label{weyl group}
    The Weyl group preserves the Dolgachev-Mukai pairing of divisors and the anti-canonical degree.
\end{corollary}

Indeed, for any two divisors $D, G\in \Pic X_s^{a,p}$, and any element $w$ of the Weyl group $W_s^{a,p}$ of the form \eqref{weyl group element} we have $w(-K_{X^{a,p}_s})=-K_{X^{a,p}_s}$

$$\langle w(D),w(F)\rangle= \langle D,F\rangle.$$

We also conclude that Weyl group preserves the anticanonical degree $$\adeg(D)=\adeg(w D).$$

\section{Divisorial $(i)$ classes}\label{chapter 3}
In this Section, in Definition \ref{def:product-divisorial-class}, we introduce divisorial $(i)$ classes and $(i)$ Weyl divisors on $X^{a,p}_s$ for $i\in \{-1,0,1\}$  that will be the main characters that we study in this paper. We will prove that the two definitions coincide for $ i\in\{-1,0\} $.

\begin{definition}\label{def:hyperplane-through-pts}
    Let $i\in\{-1,0,1\}.$ We will be using $H^{a-2-i}$ to denote a hyperplane class passing through $a-2-i$ points, which means 
    \[H^{a-2-i}=H_j-\displaystyle\sum_{r\in \mathcal{A}}E_r\] 
for $\mathcal{A}\subset\{1, \dots, s\}$  an index set of size $a-2-i$ and for some $j\in\{1,\dots, p-1\}$. 
We will be using $H^{a-2-i}_{j,\mathcal{A}}$ if we are emphasizing the particular hyperplane class of the $j^{\text{th}}$ component passing through points of index in $\mathcal{A}$.
\end{definition}

\begin{definition}\label{def:product-divisorial-class}
Let \(i\in\{-1,0,1\}\) and $D\in \Pic X_s^{a,p}$ be a divisor.
\begin{enumerate}
    \item We say $D$ is a {\it divisorial \((i)\) class} on $X_s^{a,p}$ if $D$ is an effective and irreducible divisor \(D\) satisfying
    \begin{enumerate}
        \item $\langle D,D\rangle=i$
        \item $\adeg(D)=2+i.$
    \end{enumerate}
    Equivalently, an effective and irreducible divisor is {\it a divisorial \((i)\) class} if
    \begin{equation}\label{eq:product-divisorial-numerical}
    \left\{
    \begin{aligned}
    (a-1)d^2
    -
    \sum_{i=1}^{p-1}d_i^2
    -
    \sum_{j=1}^s m_j^2
    &=i,\\
    ad-\sum_{j=1}^s m_j
    &=2+i.
    \end{aligned}
    \right.
    \end{equation}
    \item We say  $D$ is a {\it $(i)$ Weyl divisor} if there exists $w\in W_s^{a,p}$ such that $D=w(H^{a-2-i})$, where $H^{a-2-i}$ is a hyperplane passing through $a-2-i$ points.
\end{enumerate}
\end{definition}

\begin{remark}
    Any $(i)$ Weyl divisor on $X^{a,p}_s$ is effective for $i\in \{-1, 0, 1\}$ by Remark \ref{rem:cr} part (3).
\end{remark}

\begin{lemma}\label{reduced} Let $i\in \{-1,0,1\}$ and $D\in \Pic X_s^{a,p}$ be an irreducible divisor 
satisfying $\langle	D,D \rangle= i$ and $\adeg D=2+i$. Then $D$ is reduced.
\end{lemma}

\begin{proof}
Assume $D$ is a non-reduced irreducible divisor satisfying $\langle	D,D \rangle= i$. Assume, for some positive integer $m>1$, we have
\[D=mF.\]

We obtain
\[
\langle	D,D \rangle= \langle	mF,mF \rangle= m^2 \cdot\langle	F,F \rangle= i.
\]
For $i\in\{-1,1\}$ we obtain  a contradiction, since $\langle	D,D \rangle$ is an integer and $m>1$.

Assume now $i=0$, then $\langle	D,D \rangle= 0$ implies $\langle	F,F \rangle= 0$. Now $\adeg D=2$ implies that $m\cdot \adeg F=2$; but the condition $m>1$ implies $m=2$,  i.e. $\adeg F=1$. A divisor with these numerical properties cannot exist, by Corollary \ref{coro}. We obtain a contradiction.
\end{proof}

\begin{proposition}\label{prop:sd}
For $i\in \{-1,0,1\}$, let $D$ be a divisorial $(i)$ class on $X_s^{a,p}$. Then

$w(D)$ is also a divisorial $(i)$ class for any Weyl group element $w\in W_s^{a,p}$.

\end{proposition}

\begin{proof}
It is enough to prove that $\Cr(D)$ is a divisorial $(i)$ class by Remark~\ref{rem:composition}.

Let $D$ be a divisorial $(i)$ class. 
We have seen in Theorem~\ref{thm:cc}
\begin{align*}
\langle \Cr(D), \Cr(D)\rangle&=\langle D, D \rangle=i\\
\adeg(\Cr D)&=\adeg(D)=2+i.
\end{align*}

Property~\eqref{item:CrEffective} of Remark~\ref{rem:cr} implies that $\Cr(D)$ is effective.
The last thing we need to check is that $\Cr D$ is irreducible. Assume by contradiction that $\Cr(D)$ is not irreducible. For $F, G\in \Pic X_s^{a,p}$ then
\[
\Cr(D)=F+G.
\]

By Property~\eqref{item:CrInvolution} of Remark~\ref{rem:cr} we have
\[
D=\Cr(F)+\Cr(G).
\]

This is a contradiction of the irreducibility of $D$. Thus $\Cr(D)$ is irreducible, and therefore a divisorial $(i)$ class.

\end{proof}

\section{Generalization of the Max  Noether inequality to $(\PP^{a-1})^{p-1}$}\label{Noether}

\noindent
The Max Noether inequality was first proved by Noether for $a=3$, $p=2$ \cite{max-noether}, (see also \cite{Dolgachev}, \cite{DO} ) and it was later generalized for arbitrary $n$, with $p=2$ in \cite{dp}. In this section we give a proof of the M. Noether inequality statement for arbitrary $p>1$.

\begin{theorem}[Generalized Max Noether inequality]
\label{thm:product-noether}
Let \(D\) be a divisor with \(d_i\ge0\) and \(d\ge m_j\ge0\) for all $i,j\ge0$ satisfying
\(\adeg(D)=c+2\text{ and }\langle D,D\rangle=c+e\),
where \(c\) and \(e\) are two integers satisfying
$-2\le c\le0,$ and $-2\le e\le1.$ If $d=1$ further assume that $\langle D, D \rangle<0$. 
Equivalently, assume that
\begin{equation}\label{eq:product-noether-numerical}
\left\{
\begin{aligned}
(a-1)d^2
-
\sum_{i=1}^{p-1}d_i^2
-
\sum_{j=1}^s m_j^2
&=
c+e,\\
ad-\sum_{j=1}^s m_j
&=
c+2.
\end{aligned}
\right.
\end{equation}
Assume that the \(m_j\) s are arranged in decreasing order. Let
\(d_k=\max\{d_1,\ldots,d_{p-1}\}.\) We have the following:
if \(s\le a-1\), then
\(
m_1+\ldots+m_s>(a-1)d-d_k.
\)
If \(s\ge a\), then
\(
m_1+\ldots+m_a>(a-1)d-d_k.
\)

\end{theorem}

\begin{proof}[Proof of Theorem \ref{thm:product-noether}]
First, notice that \(d\neq0\). Indeed, if \(d=0\), then \(d_i=m_j=0\)
for all \(i,j\), forcing \(c=-2\) and \(e=2\), contrary to \(e\le1\).

Suppose first that \(d=1\). Since \(\sum_{i=1}^{p-1}d_i=1\), we have \(d_k=1\) and
\(\sum_{i=1}^{p-1}d_i^2=1\). Hence, since
\(\langle D,D\rangle\le-1\), we have
\[
\sum_{j=1}^s m_j^2\ge a-1.
\]

Since \(0\le m_j\le d=1\), each \(m_j\) is either zero or one, and therefore
at least \(a-1\) multiplicities are equal to one. Thus \(s\ge a-1\).
Allowing \(m_a=0\) when \(s=a-1\), we have
\(m_1+\ldots+m_a\ge a-1>a-2=(a-1)d-d_k\), which proves the statement.

We may therefore assume that \(d\ge2\).

\medskip

\noindent\textit{Case 1. \(s\le a-1\).}
The condition \(\operatorname{adeg}(D)=c+2\) gives
\[
m_1+\ldots+m_s=ad-c-2.
\]

Consequently, since \(d\ge2\), \(d_k\ge1\), and \(c\le0\),
\[
m_1+\ldots+m_s-(a-1)d+d_k
=
d+d_k-c-2
\ge
1.
\]

\medskip

\noindent\textit{Case 2. \(s\ge a\) and \(d>m_1\).}
We have \(m_j\le d-1\) for every \(j\). Moreover,
\[
\sum_{j=1}^s m_j=ad-c-2,
\]
and at least \(a\) multiplicities are positive. Indeed, otherwise
\(\sum_{j=1}^s m_j\) would be at most \((a-1)(d-1)\), but
\[
ad-c-2-(a-1)(d-1)=d+a-c-3>0.
\]

Thus, we may make the following definition. For \(1\le j\le a\), set
\[
q_j:=
\frac{\sum_{\ell=j}^s m_\ell^2}
{\sum_{\ell=j}^s m_\ell}.
\]

Since \(m_j\ge m_\ell\) for every \(\ell\ge j\), we have \(m_j\ge q_j\).
Define
\[
r_j:=m_j-q_j\ge0.
\]

The numerical conditions and a direct computation give
\begin{equation}\label{eq:product-q1}
q_1
=
\frac{
(a-1)d^2-\sum_{i=1}^{p-1}d_i^2-c-e
}{
ad-c-2
}.
\end{equation}
\begin{equation}\label{eq:product-q-recursion}
q_j
=
q_{j-1}
-
r_{j-1}
\frac{m_{j-1}}{m_j+\ldots+m_s},
\qquad
2\le j\le a.
\end{equation}

For every \(2\le j\le a\), we have
\begin{align*}
m_j+\ldots+m_s
&=
ad-c-2-(m_1+\ldots+m_{j-1})\\
&=
(a+1-j)d
+
(d-m_1)+\ldots+(d-m_{j-1})
-c-2\\
&\ge
(a+1-j)d+j-c-3.
\end{align*}

Using \(m_{j-1}\le d-1\) and the preceding estimate in
\eqref{eq:product-q-recursion}, we obtain
\begin{align}
q_j
\ge
q_{j-1}
-
r_{j-1}
\frac{d-1}{(a+1-j)d+j-c-3}.
\label{eq:product-q-estimate}
\end{align}

Since \(m_j=q_j+r_j\) for \(1\le j\le a-1\) and \(m_a\ge q_a\), iterating
\eqref{eq:product-q-estimate}, we obtain
\begin{align}
m_1+\ldots+m_a
&\ge
(q_1+r_1)+\ldots+(q_{a-1}+r_{a-1})+q_a
\notag\\
&\ge
(q_1+r_1)+\ldots+(q_{a-2}+r_{a-2})
+
2q_{a-1}\notag\\
&\qquad
+
r_{a-1}
\left(
1-\frac{d-1}{d+a-c-3}
\right)
\notag\\
&\ge
(q_1+r_1)+\ldots+(q_{a-3}+r_{a-3})
+
3q_{a-2}
\notag\\
&\qquad
+
r_{a-2}
\left(
1-2\frac{d-1}{2d+a-c-4}
\right)
+
r_{a-1}
\left(
1-\frac{d-1}{d+a-c-3}
\right)
\notag\\
&\ge
a q_1
+
\sum_{\ell=1}^{a-1}
r_\ell
\left(
1-(a-\ell)
\frac{d-1}{(a-\ell)d+\ell-c-2}
\right).
\label{eq:product-main-estimate}
\end{align}

For \(1\le\ell\le a-1\),
\begin{align*}
1-(a-\ell)
\frac{d-1}{(a-\ell)d+\ell-c-2}
&=
\frac{a-c-2}{(a-\ell)d+\ell-c-2}
\ge0,
\end{align*}
because \(a\ge2\) and \(c\le0\) imply that the numerator is non-negative,
while \(d\ge2\) and \(a>\ell\) imply
\begin{align*}
(a-\ell)d+\ell-c-2
&\ge
2(a-\ell)+\ell-2\\
&\ge
2(a-1)-\ell\\
&\ge
1.
\end{align*}

Since \(r_\ell\ge0\), \eqref{eq:product-main-estimate} implies
\begin{equation}\label{eq:product-sum-q1}
m_1+\ldots+m_a\ge a q_1.
\end{equation}

Set \(T:=(a-1)d-d_k\ge0.\) We now show \(aq_1>T.\) If we have this, then combining this inequality with
\eqref{eq:product-sum-q1} gives
\[
m_1+\ldots+m_a>a q_1>T=(a-1)d-d_k,
\]
which is the desired result. 

Since \(ad-c-2>0\), we can compute the following using \eqref{eq:product-q1} and \(adT=a((a-1)d^2-dd_k)\) so that \(aq_1>T\) is equivalent to showing the following is positive.
\begin{align}
&a\left(
(a-1)d^2-\sum_{i=1}^{p-1}d_i^2-c-e
\right)
-
(ad-c-2)T\notag\\
=&
a\left(
dd_k-\sum_{i=1}^{p-1}d_i^2
\right)
+
(c+2)T
-
a(c+e),
\label{eq:last ineq}
\end{align}

If $c+e\le-1,$ then the first two terms on the right are non-negative, while
\(-a(c+e)>0\), so~\ref{eq:last ineq} is positive as desire.

If $c+e=0,$ then~\ref{eq:last ineq} fails to be positive only when it is $0,$ which implies $a=2$ and $d=d_k.$ However, then $T=0,$ so we may deal this case directly with showing $m_1+m_2>T=0.$ Notice that the second condition of~\ref{eq:product-noether-numerical} becomes
\(
m_1+\ldots+m_s=2d-2-c>0,
\) so the result follows.\

If $c+e=1,$ then $c=0$ and $e=1.$ When $a\ge3,$ we have 
\[
a\left(
dd_k-\sum_{i=1}^{p-1}d_i^2
\right)
+
2T
-
a,
\]
and $T=(a-1)d-d_k\ge 2(a-2),$ so that $2T-2>0.$ If $a=2,$ similarly it fail only when it is $0,$ that happens only if $d_1=d_2=1$ and $d=2.$ However, \ref{eq:product-noether-numerical} gives that $\sum_{j=1}^s m_j=2$ and $\sum_{j=1}^s m_j^2=1,$ which is impossible.

\medskip

\noindent\textit{Case 3. \(s\ge a\) and \(d=m_1\).}
We prove this case by induction on \(a\). The base case is \(a=2\). Since
\(m_1=d\), \(m_2\ge0\), and \(d_k>0\), we have
\[
m_1+m_2\ge d>d-d_k=(a-1)d-d_k.
\]

Assume now that \(a\ge3\) and that the result holds with \(a\) replaced
by \(a-1\). Removing \(m_1=d\) from the two numerical conditions gives
\begin{align*}
(a-2)d^2
-
\sum_{i=1}^{p-1}d_i^2
-
\sum_{j=2}^s m_j^2
&=
c+e,\\
(a-1)d-\sum_{j=2}^s m_j
&=
c+2.
\end{align*}
These are precisely the numerical conditions of the theorem with \(a\)
replaced by \(a-1\). Moreover, \(s-1\ge a-1\), while \(d\), the \(d_i\)'s,
and \(d_k\) remain unchanged, and each \(m_i\) is replaced by
\(\overline{m_i}=m_{i+1}\).

If \(d>m_2\), the conclusion follows from Case 2 applied with parameter
\(a-1\). If \(d=m_2\), it follows from the induction hypothesis. In either
case,
\[
m_2+\ldots+m_a>(a-2)d-d_k.
\]
Since \(m_1=d\), we obtain
\[
m_1+\ldots+m_a
>
d+(a-2)d-d_k
=
(a-1)d-d_k.
\]
This completes the proof.
\end{proof}

\begin{corollary}
If D is a divisor satisfying the
hypothesis of Theorem \ref{thm:product-noether},which is
\begin{equation}
    \left\{
    \begin{aligned}
    \langle D, D \rangle=c+e\\
    \adeg(D)= c+2
    \end{aligned}
    \right.
\end{equation}
with $d_j$'s and $m_i$'s denoted and ordered the same way, then the divisor D can be Cremona reduced to a divisor
of a smaller multidegree d by $\Cr_I^{H_k}$ where $I=\{p_1,\cdots,p_a\}$.
\end{corollary}
\begin{proof}
To see this, one can refer to equation\eqref{eq:crem} to see how a Cremona transformation acts on a divisor D.
\end{proof}

\begin{remark}
There does not exist a divisor that satisfies all the conditions of Theorem~\ref{thm:product-noether} such that all multiplicities $ m_i=0$.

Indeed, if there is such a divisor, the $\adeg$ implies that $0\le ad\le 2.$ Thus by $a\ge 2$ we have only two cases, which either $d=0$ or $d=1, a=2,$ and self intersection will prove both case is impossible.  
\end{remark}

\section{Generalization of Nagata's correspondence}\label{Nagata}

In this section, the most important result is the proof of a generalization of Nagata's correspondence for $X^{a,p}_s$, Theorem \ref{thm:weyl3}. We also prove a Base locus Lemma for $(-1)$ Weyl divisors, Lemma \ref{lem:base locus lemma}. In particular, we prove the non-existence of some divisors $D$ of particular arithmetic conditions,  Theorem \ref{thm:dol} and Corollary \ref{coro}.

Let $H^{a-2-i}$ be a hyperplane in the fiber direction passing through $a-2-i$ points from Definition~\ref{def:hyperplane-through-pts}. 

\begin{theorem}\label{thm:weyl3} Let $i\in\{-1,0\}$ and $D$ be a divisor in $\Pic X_s^{a,p}$. Then $D$ is a divisorial $(i)$ class if and only if it is in the orbit of $H^{a-2-i}$ under the action of the Weyl group, i.e., an $(i)$ Weyl divisor.

In particular, the Weyl group acts transitively on the set of divisorial $(i)$ classes. 
\end{theorem}

The first part of the proof of Theorem~\ref{thm:weyl3} follows from the following lemma:

\begin{lemma}\label{lem:exceptional} Let $i\in\{-1,0,1\}$.  A proper transform $H^{a-2-i}$ of a hyperplane  passing through $a-2-i$ points is a divisorial $(i)$ class for $i\in \{-1,0,1\}$.
	
Moreover, every exceptional divisor $E_k$ is a divisorial $(-1)$ class for $1\leq k \leq s$.

\end{lemma}

\begin{proof}

For $i\in\{-1,0,1\}$ we have
\begin{align*}
 &\langle H^{a-2-i}, H^{a-2-i} \rangle =i \\
\frac{1}{ap-a-p}&\langle H^{a-2-i}, - K_{X_s^{a,p}} \rangle =i+2
\end{align*}

Moreover, the proper transform of the hyperplane passing through $a-2-i$ points, $H^{a-2-i}$, is effective and irreducible. The same argument shows that $E_k$ is also a divisorial $(-1)$ class.

\end{proof}

Recall that Theorem~\ref{thm:cc} and Proposition~\ref{prop:sd} imply that the Weyl group preserves the intersection pairing of Dolgachev-Mukai and divisorial $(i)$ classes.
In other words, if $w\in W_s^{a,p}$, then we have 
	\begin{itemize}
		\item $\langle w(D), w(F) \rangle=\langle D, F \rangle$. 
		\item If $D$ is a divisorial $(i)$ class then $w(D)$ is a divisorial $(i)$ class.
	\end{itemize}

This proves the following corollary.

\begin{corollary}\label{cor:weyl2} Let $i\in \{-1,0,1\}$. If $D$ is an $(i)$ Weyl divisor, then $D$ is a divisorial $(i)$ class.

\end{corollary}

For the rest of the proof of Theorem~\ref{thm:weyl3}, it suffices to prove the converse of Corollary~\ref{cor:weyl2} in $X_s^{a,p}$. 

\begin{lemma}[Base Locus Lemma]\label{lem:base locus lemma}
Let an effective divisor $D$ in $X_s^{a,p}$ and let $F$ be a $(-1)$ Weyl divisor in $X_s^{a,p}$ satisfying
\[
-k_F=\langle D, F \rangle< 0.
\]
Then
$F$ is a fixed component of $D$ with multiplicity of containment $k_F>0$.
\end{lemma}
\begin{proof}
    If the degree of $F$ is zero, then this is obvious.
    
    If the degree of $F$ is greater than zero. Then there exist some $w\in W_s^{a,p}$ such that $F = w(E_i).$ Let $\eta=w^{-1}$ in $W_s^{a,p}.$ Then 
    $$\langle D, F \rangle=\langle D, w(E_i) \rangle=\langle \eta(D), E_i \rangle <0$$ 
    Since D is effective, $\eta(D)$ is also effective and it contains $E_i$ with multiplicity at least $k_F>0.$ By the property of Weyl actions, this means that $D$ contains $w(E_i)=F$ with multiplicity at least $k_F>0.$
\end{proof}

\begin{proof}[Proof of Theorem~\ref{thm:weyl3}] Let $\displaystyle D=\sum_{j=1}^{p-1}d_jH_j-\sum_{r=1}^s m_rE_r\in \Pic X_s^{a,p}$.  
If $D$ is an $(i)$ Weyl divisor, then $D$ is a divisorial $(i)$ class by Corollary~\ref{cor:weyl2}. \\

Conversely, assume that $D$ is a divisorial $(i)$ class on $ X_s^{a,p}$. We prove the statement by induction on the multidegree $d$. For convenience, order multiplicities increasingly, so that $m_1\geq m_2\geq\dots\geq m_s$.

If $d=0$, the irreducibility assumption implies  $D=E_1$ so $i=-1$ and one can check that $\Cr E_1$ is in $H^{a-1}$.

If $d=1$, all multiplicities are at most $1$ and by irreducibility the self intersection condition 
\[
(a-2)-\sum_{r=1}^s m_r=i
\]
implies that the number of non-zero multiplicities is $a-2-i$. Therefore $D$ is the hyperplane passing through $a-2-i$ points. Again the result follows by Lemma~\ref{lem:exceptional}.

Assume now that $d\geq 2$. If $s\geq a$ then Theorem~\ref{thm:product-noether} for $c=i$ and $e=0$ implies that 
\[
m_1+\ldots+m_a>(a-1)d-d_k.
\]
Apply a standard Cremona transformation based on points $p_1, \ldots, p_{a}$. Equation~\eqref{eq:crem} implies that $\mdeg (\Cr D)< \mdeg D$. By Proposition~\ref{prop:sd}, we see that $\Cr D$ is also a divisorial $(i)$ class of smaller multidegree. The induction hypothesis implies $\Cr D\in W_s^{a,p}\cdot H^{a-2-i}$, and therefore $D\in W_s^{a,p}\cdot H^{a-2-i}$, where $H^{a-2-i}$ represents a hyperplane passing through $a-2-i$ points, so it is a $(i)$ Weyl divisor.

Assume $d\geq 2$ and $s\leq a-1$. Since $D$ is an effective divisor, we know $d\geq m_i$ that implies $(a-2)d\geq \sum_{r=1}^{a-2} m_{r}\geq 0$ where $m_k=0$ if $k>s$.
Moreover,  Theorem~\ref{thm:product-noether} implies that $\sum_{r=1}^s m_r>(a-1)d-d_k\ge(a-2)d\geq \sum_{r=1}^{a-2} m_r$. We conclude $s=a-1$.

Moreover, since $(a-1)d-d_k-\sum_{r=1}^{a-1}m_r=\langle D, H^{a-1}_k\rangle<0$ for the by the Base Locus Lemma \eqref{lem:base locus lemma}, we obtain that the hyperplane passing through the $a-1$ points is in the base locus of the divisor $D$. However, the definition of a divisorial $(i)$ class implies that $D$ is irreducible. We conclude that $D$ is a hyperplane passing through $a-1$ points; therefore, it is a $(-1)$ Weyl divisor and $\mdeg(D)=1$.

\end{proof}

\begin{theorem}\label{thm:dol} There are no irreducible effective divisors $D$ on $X_s^{a,p}$ with $ \langle D, D \rangle=r\in \{-3, -2\}$ and $\adeg(D)=-2-r$.
\end{theorem}

\begin{proof} We assume by contradiction that such divisor $D$ exist. Since $D$ is irreducible, all multiplicities are positive; since $D$ is effective, all degrees are positive, and the multidegree is greater than or equal to any multiplicity. Let $\adeg(D)=-2-r=c+2$, so $c=-r-4\in \{-1,-2\}$. Moreover, $\langle D, D \rangle=r=c+e$ implies $e=r-c=2r+4\in \{-2, 0\}$. We conclude that the divisor $D$ satisfies the hypothesis of Theorem~\ref{thm:product-noether} and so the divisor $D$ is not Cremona reduced. We will apply Cremona transformations to reduce the degree, and we recognize that $\Cr D$ is an irreducible, effective divisor, therefore satisfying the same hypothesis of the theorem.

We apply a sequence of Cremona transformations to transform the divisor $D$ to an effective divisor of minimal multidegree $w(D)$. If the multidegree of $w(D)$ is zero, by irreducibility and effectivity, $w(D)=m_iE_i$ for some $m_i\in\mathbb{Z}$ positive,  which is impossible to have $ \langle w(D), w(D) \rangle=\langle D, D \rangle\in \{-3, -2\}.$

\end{proof}

\begin{corollary}\label{coro}
There are no irreducible effective divisors $D$ on $X_{n,s}$ with $ \langle D, D \rangle=0$ and $\adeg(D)=1$.

\end{corollary}
\begin{proof}
Assume by contradiction that such a divisor exists. Apply Theorem \ref{thm:product-noether} for $c=-1$ and $e=1$ to conclude that $D$ is not Cremona reduced. Therefore, one can apply a Weyl group element until $d=1$, and by the effectivity assumption all other multiplicities are at most $1$
 so $w(D)= H_i-\sum_{k=1}^{q} E_k$. Now $ \langle D, D \rangle=(a-2)-q=0$ implies that $q=a-2$ but $\adeg(D)=(a)-(a-2)=2\neq 1$ and this gives a contradiction.
\end{proof}

\section{Irreducibility Criterium of divisorial $(i)$ classes.}\label{s:irreduc}
Irreducibility of divisors is a non-trivial statement in algebraic geometry. In this section, Theorem \ref{thm:do2} states that effective divisors with some arithmetic conditions are irreducible. The first version of the statement was proved by Dumitrescu-Osserman for $(-1)$ curves, in \cite{DO}. This was later generalized by Dumitrescu and Priddis in \cite{dp}.

\begin{remark}
Notice that an effective divisor can never have a negative intersection with a $(i)$-divisorial class with $i\in\{0,1\}$. For example with $i=0$,  assume there exist an effective divisor $D$ say that $\langle D, H^{a-2}\rangle<0$. This is equivalent to the inequality that
\[
(a-1)d-d_j-\sum_{i}^{a-2} m_i<0.
\] 
Indeed, $H^{a-2}$ is in particular an effective divisor therefore $d\geq m_i$ for every $1\leq i\leq a-2$, leading to a contradiction. This observation can be generalized to any divisorial $(i)$ class for $i\in\{0,1\}$. 
\end{remark}

\begin{theorem}\label{thm:do2} Let $i\in \{-1,0\}$. The divisor $D$ is a divisorial $(i)$ class on $X_s^{a,p}$ if and only if $D$ is effective satisfying numerical conditions \eqref{eq:product-divisorial-numerical} and for all multidegrees $0<d'<d$ and all divisorial $(-1)$ classes $D'$ of multidegree $d'$ we have $\langle D, D' \rangle\geq 0$.
\end{theorem}

\begin{proof}

Proceeding with the proof, assume $D$ is a divisorial $(i)$ class that fails the last condition of the statement of the theorem. Then there exists a divisorial $(-1)$ class $D'$ of multidegree $d'$ smaller than $d$, so that $\langle D, D' \rangle< 0$. By the Base Locus Lemma~\ref{lem:base locus lemma}, $D'$ is a fixed component of $D$ so $D$ can be written as the sum of two divisors $D'$ and $D''$,
\[
D=D'+D''.
\]
This gives a contradiction since $D$ is irreducible.

Conversely, assume that $D$ satisfies the conditions \eqref{eq:product-divisorial-numerical}; we will use induction on $d=\mdeg D$ to show that $D$ is irreducible.

\begin{enumerate}
\item For the base case $i=-1$, $d=0$, conditions \eqref{eq:product-divisorial-numerical} imply that $m_1=-1$ and all other multipilicities are zero, so $D=E_1,$ a $(-1)$ Weyl divisor by Lemma~\ref{lem:exceptional} . 
 We remark that for $d=0$ and $i=0$, condition \eqref{eq:product-divisorial-numerical} has only the trivial solution $D=0$, so we assume that the degree is positive.
\item If $i\in\{-1, 0\}$ and $d=1$, one obtains $m_k\geq 0$ with $(a-2)-\sum_{k=1}^s m_k^2=i$ and also $a-\sum_{k=1}^{s} m_k=2+i$.  If you subtract the two equations you obtain $\sum_{k=1}^{s} m_k \cdot (m_k - 1)=0$ i.e. $m_k\in \{0,1\}$ for all $k\in \{1,\ldots,s\}$. Therefore we have equality so $s=a-2-i$ and $m_k=1$ for all $k\in \{1,s\}$. For $d=1$ we concluded that $D$ is an $(i)$ divisorial class via Lemma \ref{lem:exceptional}.
\end{enumerate}

Let $d\geq 1$. By the induction hypothesis, we know the theorem holds for all divisors $D'$ of degree $ d' <d$. 
We prove the remainder of the statement contrapositively, namely, assuming $D$ fails the irreducibility condition, we will prove that there exists a divisorial $(i)$ class $D'$ of multidegree $ d' <d$ so that $\langle D' D' \rangle< 0$. By induction, we know this statement holds for divisors of multidegree smaller than $D$, and we want to prove it for $D$.

If $D$ is not irreducible then there exist $D_1$ and $D_2$---two effective divisors---satisfying
\[
D=D_1+D_2.
\]

We assume all multiplicities of $D$ are non-negative; if not, the statement follows trivially.
By Theorem~\ref{thm:product-noether} for $c=i$ and $e=0$, there exist indices $i_1,\ldots,i_{a}$ and $k$ so that
\[
m_{i_1}+\ldots+m_{i_{a}}> (a-1)d-d_k
\]
Applying a standard Cremona transformation based on set $I=\{p_1, \cdots, p_{a}\}$ and hyperplane $H_k$, denote by $\Cr:=\Cr_I^{H_k}$ and $\overline{D}=\Cr D$. Then $\overline{D}$ is effective, satisfies conditions \eqref{eq:product-divisorial-numerical} by Theorem~\ref{thm:cc}, and has smaller degree than $D$. But $\overline{D}$ is not irreducible since 
\[
\overline{D}=\Cr(D)=\Cr (D_1)+\Cr(D_2).
\]
By the induction hypothesis on $\overline{D}$, there exists a divisorial $(-1)$ class $F$, of degree smaller than degree of $D$ so that 
\[
\langle \overline{D}, F \rangle< 0.
\]

We perform the standard Cremona transformation on the index set $I$ and $H_k$ on $F$ and denote by $D':=\Cr(F)$. Proposition~\ref{prop:sd} implies that $D'$ is a divisorial $(-1)$ class. Theorem~\ref{thm:cc} implies that 
\begin{align*}
\langle D, D' \rangle&=\langle \Cr\Cr(D), \Cr(F) \rangle\\
&=\langle \Cr(D), F \rangle\\
&=\langle \overline{D}, F \rangle\\
&<0
\end{align*}
This proves the claim.
\end{proof}

\subsection{ Further questions}\label{further question} For $p=2$, in \cite{dm1} Dumitrescu and Miranda introduce the notion of {\it a Weyl $r$ plane} as an element of the effective  Weyl orbit of the strict transform of an $r$-dimensional plane passing through $r+1$ points in $A_r(\Bl_s\mathbb{P}^{a-1})$ for $1\leq r\leq a-1$. 
Here, $A_r(X)$ stands for the group of classes of cycles of dimension $r$ of the Chow ring of $X$.
In \cite{bdp4}, Brambilla, Dumitrescu and Postinghel introduced {\it Weyl cycles of dimension $r$} as all connected components contained in the intersection of $(-1)$ Weyl divisors that are orthogonal with respect to the Dolgachev-Mukai pairing for $\Bl_s\mathbb{P}^{a-1}$. In Theorem 1.1 \cite{bdps2}, the authors proved that for Mori dream spaces the two notions above coincide.
We complete Question \ref{chamber decomposition} by the following questions that help determine the birational geometry of $X^{a, p}_s$.

 \begin{question}\label{question 2} 	Let $X^{a,p}_s=\Bl_s(\mathbb{P}^{a-1})^{p-1}$ be a Mori dream space.
 \begin{enumerate}
\item Do the two notions of the Weyl $r$-planes and the Weyl cycles of dimension $r$  extend to $X^{a,p}_s$ and coincide?
\item Does the stable base locus any effective divisor of $X^{a,p}_s$ identify with the two notions of Weyl $r$-planes or Weyl cycles of dimension $r$?
 \end{enumerate}
     
 \end{question}

Question \ref{question 2} holds for $p=2$ and the two notions of Weyl $r$-planes determine the birational geometry of $\Bl_s\mathbb{P}^{a-1}$, inducing the walls of its Mori chamber decomposition \cite{bdp3}, \cite{bdps1} and \cite{bdps2} of Question \ref{chamber decomposition}; extending beyond the MDS hypothesis.

\end{document}